\documentclass[a4paper,12pt]{article}

\usepackage[T1]{fontenc}
\usepackage[utf8]{inputenc}
\usepackage[english]{babel}
\usepackage{indentfirst}
\usepackage{amsfonts,amssymb,amsmath,amsthm}
\usepackage{mathtools}
\usepackage{array}
\usepackage{float}
\usepackage{url}
\usepackage{hyperref}

\usepackage{geometry}
\newtheorem{theorem}{Theorem}
\newtheorem{lemma}{Lemma}

\title{The Borsuk Problem for Subsets of the Vertices\\ of the $\{-1,0,1\}$-Cube in Dimensions 7 and 8}
\author{Igor Batmanov}
\date{}

\begin{document}

\maketitle

\begin{abstract}
We show that the Borsuk conjecture holds for subsets of the vertices of the cube
$\{-1,0,1\}^n$ in dimensions $7$ and $8$: every subset with at least two points can be
partitioned into $n+1$ parts of smaller diameter. Previously this was known for
$n\le 6$. For every squared diameter and every number of zero coordinates of a vertex of
the set we construct a finite family of supersets that covers all relevant sets up to
isometries of the cube, and verify by computer that the diameter graphs of these
supersets are $(n+1)$-colourable. For $n=8$ the hardest cases are split according to the
type of a diametral edge at a vertex with the fewest zero coordinates and are solved by a
parallel cube-and-conquer enumeration with the SAT solver \textbf{kissat} and a local
search; all colourings are checked independently.
\end{abstract}

\section*{Introduction and statement of the result}

For a bounded set $A\subset\mathbb{R}^n$ of positive diameter, the Borsuk number $b(A)$ is
the smallest number of parts in a partition
\[
   A=A_1\bigsqcup\dots\bigsqcup A_{b(A)},\qquad \operatorname{diam}A_i<\operatorname{diam}A.
\]
Borsuk's conjecture, $b(A)\le n+1$ for every bounded $A\subset\mathbb{R}^n$, was disproved
by Kahn and Kalai in 1993 \cite{Kahn93}. Counterexamples in the form of subsets of the
vertices of the Boolean cube $\{0,1\}^n$ are known for $n\ge 560$ \cite{Rai2,Rai3}, and
the record counterexample, in dimension $64$, is a two-distance set
\cite{Bond14,Jen14}. For subsets of the Boolean cube the conjecture was verified for
$n\le 9$ \cite{Ziegler99,Goldstein12} and for $n\in\{10,11\}$ \cite{BV25}.

We consider the ternary cube $M_n=\{-1,0,1\}^n$ with the Euclidean metric; its subsets
are the vertex sets of $(-1,0,1)$-polytopes. For them the conjecture was verified by
Goldstein for $n\le 6$ \cite{Goldstein12}.

\begin{theorem}
For every subset $V\subset\{-1,0,1\}^n$, $|V|\ge 2$, with $n\in\{6,7,8\}$ one has
$b(V)\le n+1$.
\end{theorem}

The case $n=6$ was known \cite{Goldstein12}; our computation verifies it independently.
As in \cite{BV25}, the proof does not enumerate the sets themselves but covers them by a
finite family of supersets whose diameter graphs are coloured by computer. Compared with
the Boolean cube two difficulties arise: the symmetry group of $M_n$ is not transitive on
the vertices, and the distance graphs are much denser. For $n=8$ this requires a finer
decomposition of the problem, described below.

\section*{Diameter graphs and covering systems}

For $u,v\in M_n$
\[
  \|u-v\|^2=\#\{i:\ \text{exactly one of } u_i, v_i \text{ is } 0\}
  +4\cdot\#\{i:\ u_i=-v_i\neq 0\}.
\]
Let $d(v)$ be the number of zero coordinates of $v$; then
$\|u-v\|^2\equiv d(u)+d(v)\pmod 2$. For $V\subset M_n$ and $k^2>0$ let $G(V;k^2)$ be the
graph on $V$ whose edges are the pairs at squared distance $k^2$. If
$\operatorname{diam}^2V=k^2$, a partition of $V$ into parts of smaller diameter is a
proper colouring of $G(V;k^2)$, so $b(V)$ is the chromatic number of this graph. For odd
$k^2$ the graph $G(M_n;k^2)$ is bipartite by the parity relation, so only even $k^2$ have
to be considered.

Let $V$ be a set of squared diameter $k^2$ with $b(V)\ge n+2$, minimal by inclusion
among such sets; we call it a \emph{minimal counterexample}. Every vertex of $V$ has a
diametral neighbour, since otherwise it could be removed. Moreover, for even $k^2$ the
numbers $d(v)$, $v\in V$, have the same parity: no edge of $G(V;k^2)$ joins the two parity
classes, so one of them alone has squared diameter $k^2$ and needs $n+2$ colours.

The symmetry group of $M_n$ is the hyperoctahedral group $B_n$ of signed permutations of
the coordinates. It preserves $d(v)$ and is transitive on the vertices with the same
number of zeros, but not on all vertices. Let $d=\min_{v\in V}d(v)$ and let $s_d$ be the
vertex with $-1$ in the first $n-d$ coordinates and $0$ in the last $d$. Moving a vertex
of $V$ with $d$ zeros to $s_d$, we may assume that
\[
   V\subseteq L'_{d,k^2}=\{v\in M_n:\ \|v-s_d\|^2\le k^2,\ d(v)\ge d,\
   d(v)\equiv d \ (\mathrm{mod}\ 2)\}.
\]
As in \cite{BV25}, a family of subsets of $M_n$ is called a \emph{covering system} for the
pair $(d,k^2)$ if every minimal counterexample with these parameters is mapped by an
element of $B_n$ into one of its members. If all members are $(n+1)$-colourable, such
counterexamples do not exist, and the pair is \emph{closed}.

The simplest covering system consists of the lens itself, and most pairs are closed by a
colouring of the whole lens $L_{d,k^2}$ (the same set without the parity condition) found
by the SAT solver within $5$\,s: for $n=8$, $41$ of the $71$ pairs with even $k^2$ whose
lens contains a pair at squared distance $k^2$. The remaining pairs, which we call
\emph{hard}, are
\begin{itemize}
  \item for $n=6$: $(0,8)$, $(1,4)$, $(1,8)$, $(2,4)$, $(2,6)$, $(2,8)$, $(3,4)$, $(3,8)$;
  \item for $n=7$: $(0,4)$, $(0,6)$, $(0,8)$, $(0,10)$, $(0,12)$, $(0,16)$, $(1,4)$,
        $(1,8)$, $(1,10)$, $(1,12)$, $(2,4)$, $(2,6)$, $(2,8)$, $(2,10)$, $(2,12)$,
        $(2,14)$, $(3,4)$, $(3,8)$, $(4,4)$, $(4,8)$;
  \item for $n=8$: the ten pairs $(0,6)$, $(0,8)$, $(0,10)$, $(1,4)$, $(1,6)$, $(2,4)$,
        $(3,4)$, $(3,8)$, $(4,4)$, $(5,4)$ and the twenty pairs of Table~1.
\end{itemize}
All hard pairs for $n\le 7$ and the ten pairs listed for $n=8$ are closed by the
enumeration of \cite{BV25} started from the single vertex $s_d$. For the twenty remaining
pairs this enumeration does not finish in reasonable time.

\section*{Edge types and the enumeration}

Fix one of these pairs $(d,k^2)$, put $s=s_d$, and let $Z$ be the set of zero
coordinates of $s$. The stabiliser of $s$ in $B_n$ permutes the nonzero coordinates of
$s$ and acts by signed permutations on $Z$. Hence a diametral neighbour $t$ of $s$ with
$d(t)\ge d$ is determined, up to this stabiliser, by its \emph{edge type}
$\tau=(z_1,a_0,a_1)$: the number $z_1$ of coordinates in $Z$ where $t_i\neq 0$, the number
$a_0$ of coordinates outside $Z$ where $t_i=0$, and the number $a_1$ of coordinates outside
$Z$ where $t_i=-s_i$. The edge types are exactly the triples of nonnegative integers with
\[
  z_1+a_0+4a_1=k^2,\qquad a_0\ge z_1,\qquad z_1\le d,\qquad a_0+a_1\le n-d .
\]
For each type we fix a representative $t_\tau$; a minimal counterexample containing the
edge $\{s,t_\tau\}$ lies in the \emph{edge lens}
$L_\tau=\{v\in L'_{d,k^2}:\ \|v-t_\tau\|^2\le k^2\}$. For example, for $(d,k^2)=(1,8)$
there are four types, and the lens $L'_{1,8}$ with $794$ vertices is replaced by four edge
lenses with $375$ to $745$ vertices.

A counterexample may contain edges of several types. To avoid treating it several
times, we order the types of the pair, $\tau_1<\dots<\tau_m$. For vertices $u,w$ with
$d(w)\ge d(u)$ the type $\tau_u(w)$ of $w$ at $u$ is defined in the same way, with $u$ in
place of $s$; it is invariant under $B_n$, and $\tau_u(w)=\tau_w(u)$ if $d(u)=d(w)$. A
diametral pair $\{u,w\}$ is called \emph{$j$-forbidden} if $d(u)=d$ and
$\tau_u(w)<\tau_j$. Let $\mathcal{K}_j$ be the class of sets $V$ with
$\{s,t_{\tau_j}\}\subseteq V\subseteq L_{\tau_j}$ and $\operatorname{diam}^2V\le k^2$ that
contain no $j$-forbidden pair.

\begin{lemma}
Every minimal counterexample with the parameters $(d,k^2)$ is $B_n$-equivalent to a
member of $\mathcal{K}_j$ for some $j$.
\end{lemma}

\noindent\emph{Proof.} For every vertex $u$ of the counterexample with $d(u)=d$ let $f(u)$
be the earliest type at $u$ of its diametral neighbours. Choose $s^*$ with the earliest
$f(s^*)=\tau_j$ and a diametral neighbour $w^*$ of $s^*$ of this type, and move $s^*$ to $s$
and $w^*$ to $t_{\tau_j}$ by an element of $B_n$. All vertices then lie in $L_{\tau_j}$, and
by the choice of $s^*$ no vertex with $d$ zeros has a diametral neighbour of a type earlier
than $\tau_j$. \hfill$\square$

The class $\mathcal{K}_j$ is invariant under the stabiliser $G_0$ of the set
$\{s,t_{\tau_j}\}$ in $B_n$, which is used for the symmetry reduction below. In part of the
computation a weaker rule was used, which removes only the diametral neighbours of $s$ of
earlier types; the members of $\mathcal{K}_j$ contain no such vertices, so both rules cover
$\mathcal{K}_j$. The twenty pairs give $59$ subproblems, one for each $j$.

Each subproblem is solved as follows. The candidates are the vertices of
$L_{\tau_j}\setminus\{s,t_{\tau_j}\}$ that form no $j$-forbidden pair with $s$ or
$t_{\tau_j}$. First the whole set of candidates together with $s$ and $t_{\tau_j}$ is given
to the solver with a long time limit; a colouring found in this way closes the
subproblem and is stored as a certificate. Otherwise a cube-and-conquer enumeration
\cite{Heule12} is run. The candidates are ordered by the number of candidates incompatible
with them (at squared distance more than $k^2$), and the list is split into a head
$P=(w_1,\dots,w_c)$ and a tail $Q$; the head is chosen to be $G_0$-invariant. A node of the
search is a set $B\supseteq\{s,t_{\tau_j}\}$ of chosen vertices together with a position in
$P$; the candidates at squared distance more than $k^2$ from a vertex of $B$ or forming a
$j$-forbidden pair with it are removed. If $B$ together with the remaining candidates (of
$P$ after the position and of $Q$) is coloured in $n+1$ colours, the node is closed.
Otherwise all remaining cases are split into disjoint ones, as in \cite{BV25}: either no
further vertex of $P$ is chosen, and then $B$ together with the remaining candidates of $Q$
must be coloured, or $w_i$ is the next chosen vertex of $P$, which gives a child node with
the set $B\cup\{w_i\}$. Thus each node contributes one coloured set to the covering
system. A child is created only if its set of chosen vertices of $P$ is the
lexicographically smallest in its $G_0$-orbit; this property passes to prefixes, so the
reduction loses no case and remains valid when the nodes are processed in parallel and in
arbitrary order. If the set of $B$ and the remaining candidates of $Q$ could not be
coloured within the largest time limit, the subproblem would remain open.

Colourings are sought by the SAT solver \textbf{kissat} \cite{kissat} and, in the final
version of the program, first by the tabu search TabuCol \cite{HertzWerra87}; a colouring
found by the local search is accepted only after a check from scratch. The correctness of
the result depends only on the colourings found: an unsuccessful or timed-out call only
causes further branching.

\section*{Results of the computation}

For $n=6$ and $n=7$ all hard pairs were closed by the enumeration of \cite{BV25}; in no
run did an uncoloured configuration remain. For $n=8$ the ten pairs listed above were
closed in the same way, and the other twenty pairs gave $59$ edge-type subproblems
(Table~1). Of these, $23$ were closed by certificates and $36$ by search trees. Four trees
are large: $2.26\cdot10^8$ nodes for $(3,14)$ and for $(3,12)$, and $1.01\cdot10^8$ and
$8.8\cdot10^7$ nodes for two types of $(2,16)$, with $17.6$ to $38.8$ hours each; the other
trees have at most $1.9\cdot10^6$ nodes. The trees took $128$ hours in total on a laptop
with an Apple M4 Pro processor, with up to $7$ parallel processes. The local search
answered $99.7\%$ of about $6.5\cdot10^8$ colouring queries. As a cross-check, the program
was run on all $134$ pairs of $n=8$ whose lens contains a pair at the given distance,
odd $k^2$ included; all $235$ certificates obtained pass an independent check that
rebuilds the candidate sets from the definitions. No subproblem remained open. This
proves the theorem.

\begin{table}[H]
    \centering
    \small
    \begin{tabular}{|c|c|c|c|r||c|c|c|c|r|}
    \hline
      Pair & Types & Cert. & Trees & Nodes & Pair & Types & Cert. & Trees & Nodes \\
    \hline
  $(0,12)$ & 2 & 1 & 1 & 12\,094 & $(2,8)$ & 5 & 0 & 5 & 6\,299 \\
  $(0,14)$ & 2 & 2 & 0 & -- & $(2,10)$ & 4 & 4 & 0 & -- \\
  $(0,16)$ & 2 & 0 & 2 & 327\,695 & $(2,12)$ & 4 & 0 & 4 & 1\,879\,369 \\
  $(0,18)$ & 1 & 1 & 0 & -- & $(2,14)$ & 3 & 3 & 0 & -- \\
  $(1,8)$ & 4 & 2 & 2 & 143 & $(2,16)$ & 3 & 0 & 3 & 188\,990\,375 \\
  $(1,10)$ & 4 & 4 & 0 & -- & $(3,12)$ & 3 & 0 & 3 & 225\,614\,471 \\
  $(1,12)$ & 3 & 0 & 3 & 1\,419\,087 & $(3,14)$ & 3 & 0 & 3 & 226\,375\,513 \\
  $(1,14)$ & 3 & 1 & 2 & 3\,421 & $(4,8)$ & 4 & 1 & 3 & 67\,433 \\
  $(1,16)$ & 3 & 0 & 3 & 13\,812 & $(4,12)$ & 2 & 2 & 0 & -- \\
  $(1,18)$ & 2 & 2 & 0 & -- & $(5,8)$ & 2 & 0 & 2 & 2\,109 \\
    \hline
  \multicolumn{5}{|c||}{} & Total & 59 & 23 & 36 & 644\,711\,821 \\
    \hline
    \end{tabular}
    \caption{The twenty pairs $(d,k^2)$ for $n=8$ split into edge types: the number of
    types (subproblems), the number of subproblems closed by a certificate and by a search
    tree, and the total number of nodes of the trees; each node contributes one coloured
    set to the covering system.}
\end{table}

The source code, the certificates with their verifier, the complete tables and the
technical details of the computation are available in the
repository\footnote{\url{https://github.com/igorbat/BorsukResearch/releases/tag/1.0.1},
folder \texttt{ternary}.}.

\section*{AI statement}

The programs used in this work were written, and the computations were run, with the
help of the AI assistant Claude (Anthropic) in the Claude Code environment; the same
assistant was used in drafting and editing the text. The author reviewed and edited the
output as needed and takes full responsibility for the content of the paper. The source
code, the certificates and their verifier are publicly available, so the computation can
be checked and repeated independently.

\end{document}